\documentclass{amsart}
\usepackage{amsfonts}
\usepackage{bbm}
\usepackage{mathrsfs}
\usepackage{color}
\usepackage{amsmath}
\usepackage{bigdelim}
\usepackage{multirow}
\usepackage{amssymb}
\usepackage{indentfirst}
\usepackage{CJK}
\usepackage{fancyhdr}
\usepackage{amscd,amssymb,amsmath,graphicx,verbatim,xy}
\usepackage[TS1,OT1,T1]{fontenc}

\newtheorem{theorem}{Theorem}[section]
\newtheorem{lemma}[theorem]{Lemma}

\theoremstyle{definition}
\newtheorem{definition}[theorem]{Definition}
\newtheorem{example}[theorem]{Example}

\theoremstyle{remark}
\newtheorem{remark}[theorem]{Remark}
\numberwithin{equation}{section}

\begin{document}

	\title[Regularizing Weight Sequences for Bounded Composition Operators ]{ Regularizing Weight Sequences for Bounded Composition Operators on Weighted Hardy Spaces }
	
	\author{Yuchi Chen}
	\address{Yuchi Chen, School of Mathematics, Jilin University,  Changchun, P. R. China}
	\email{chenyc25@mails.jlu.edu.cn}
	
	\author{Dequan Fan}
	\address{Dequan Fan, School of Mathematics, Jilin University,  Changchun, P. R. China}
	\email{fandequan05@gmail.com}

	\author{Bingzhe Hou}
	\address{Bingzhe Hou, School of Mathematics, Jilin University, 130012, Changchun, P. R. China}
	\email{houbz@jlu.edu.cn}
	
	\date{}
	\thanks{}
	\begin{abstract}
    We provide a regularization from slowly oscillating sequences to sequences of polynomial growth, which is used to characterize the weight sequences for boundedness of composition operators on weighted Hardy spaces on the unit disk. Then, following from the work of Lef\`{e}vre, Li, Queff\'elec, Rodr\'iguez-Piazza and the work of Hou and Jiang, we prove that every disk automorphism induces a bounded composition operator if and only if the weight sequence is equivalent to some sequence of polynomial growth; every analytic self-map induces a bounded composition operator if and only if the representative can also be chosen non-increasing. The construction uses dyadic interpolation of the logarithms of the weights.
	\end{abstract}
	\maketitle

	\section{ Introduction and preliminaries}

    Denote by \(\operatorname{Hol}(\mathbb D)\) and
    \(\operatorname{Hol}(\overline{\mathbb D})\) the spaces of analytic functions
    on the open unit disk \(\mathbb D\) and on an open neighborhood of the
    closed unit disk \(\overline{\mathbb D}\), respectively. Let
    \(w=\{w_k\}_{k=1}^{\infty}\) be a sequence of positive numbers and
    write \(\beta=\{\beta_k\}_{k=0}^{\infty}\), where
    \[
    \beta_0=1,\qquad \beta_k=\prod_{j=1}^k w_j\quad(k\geq1).
    \]
    The weighted Hardy space \(H_\beta^2\) induced by \(w\) (or \(\beta\)) is
    defined by
    \[
    H_\beta^2=\left\{ f(z)=\sum_{k=0}^{\infty}\widehat f(k)z^k:
    \sum_{k=0}^{\infty}|\widehat f(k)|^2\beta_k^2<\infty\right\}.
    \]
    It is a complex separable Hilbert space with inner product and norm
    \[
    \langle f,g\rangle_{H_\beta^2}
    =\sum_{k=0}^{\infty}\beta_k^2\widehat f(k)\overline{\widehat g(k)},
    \qquad
    \|f\|_{H_\beta^2}
    =\left(\sum_{k=0}^{\infty}\beta_k^2|\widehat f(k)|^2\right)^{1/2}.
    \]
    The sequence \(\{z^n/\beta_n\}_{n=0}^{\infty}\) is an orthonormal basis
    of \(H_\beta^2\). We denote by \(\|T\|_{H_\beta^2}\) the operator norm on
    \(H_\beta^2\) and by \(\|f\|\) and \(\|T\|\) the corresponding norms on
    the classical Hardy space \(H^2\). Throughout, we assume that
    \(\liminf_{n\to\infty}\beta_n^{1/n}\geq 1
\), which ensures that
    \(H_\beta^2\subseteq\operatorname{Hol}(\mathbb D)\).
    
    An analytic self-map \(g\colon\mathbb D\to\mathbb D\) induces the
    composition operator \(C_g\) on \(\operatorname{Hol}(\mathbb D)\),
    defined by \(C_g f=f\circ g\).
    
    Denote by \(\operatorname{Aut}(\mathbb D)\) the analytic automorphism
    group of \(\mathbb D\). Each \(\phi\in\operatorname{Aut}(\mathbb D)\)
    is of the form
    \[
    \phi(z)=e^{i\theta}\frac{z_0-z}{1-\overline{z_0}z},
    \qquad z_0\in\mathbb D,\quad\theta\in\mathbb R.
    \]
    
    The boundedness and norms of composition operators on weighted Hardy
    spaces have been studied in numerous articles, see
    \cite{Zorboska,KrieteMacCluer,CowenMacCluer,MacCluerEtAl,Hammond,BourdonEtAl,HammondPatton,GallardoPartington,GallardoSchroderus}
    for instance. Composition operators induced by disk automorphisms are
    bounded on the classical Hardy space \(H^2\) and on standard weighted
    Bergman and Dirichlet spaces. For general weighted Hardy spaces,
    determining boundedness was a longstanding problem, even for
    composition operators induced by disk automorphisms.  Lef\`{e}vre, Li, Queff\'elec and Rodr\'iguez-Piazza completely solved this problem \cite{LLQR} in 2025.
    
    A useful observation is that changing to an equivalent norm preserves
    boundedness of composition operators. Indeed, suppose \(H_\beta^2\) and
    \(H_\alpha^2\) coincide as sets of functions, with
    \(A\|f\|_{H_\beta^2}\leq\|f\|_{H_\alpha^2}\leq B\|f\|_{H_\beta^2}\)
    for \(0<A\leq B<\infty\). If \(C_g\) is bounded on \(H_\beta^2\), then
    \[
    \|C_g f\|_{H_\alpha^2}
    \leq B\|C_g f\|_{H_\beta^2}
    \leq (B/A)\|C_g\|_{H_\beta^2}\|f\|_{H_\alpha^2}.
    \]
    Thus \(C_g\) is bounded on \(H_\alpha^2\); the converse follows by symmetry.
    
    Since boundedness is preserved under equivalent norms, it is natural to
    ask which weight sequences give the same space with equivalent norms.
    This motivates the following notion of equivalence. Two positive
    sequences \(\beta\) and \(\alpha\) are called \emph{equivalent}, denoted by
    \(\beta\asymp\alpha\), if there exist constants \(0<A\leq B<\infty\) such that
    \[
    A\leq\frac{\alpha_n}{\beta_n}\leq B,\qquad n\geq0 .
    \]
    The defining norm formulas then give \(H_\beta^2=H_\alpha^2\) with equivalent
    norms. Conversely, testing the norm inequalities on the monomials \(z^n\)
    gives \(\beta\asymp\alpha\). Our weight \(\beta_n\) corresponds to \(\beta_n\) in \cite{HouJiang} and to the square root of the weight in \cite{LLQR}.
    
    The motivation of this paper is to find a representative of polynomial growth in each equivalence class for which all composition operators induced by disk automorphisms are bounded. For classes on which every analytic self-map induces a bounded composition operator, we seek a representative whose weight is also non-increasing. We first recall the known boundedness criteria that guide this choice.
    
    Hou and Jiang \cite{HouJiang} introduced the notion of a weighted Hardy
    space of polynomial growth and proved the following boundedness result.
    
    \begin{definition}[\cite{HouJiang}]\label{def:polynomial-growth}
    Let \(w=\{w_k\}_{k=1}^{\infty}\) be a sequence of positive numbers with \(w_k\to1\). Write \(\beta=\{\beta_n\}_{n=0}^{\infty}\), where \(\beta_0=1\) and \(\beta_n=\prod\limits_{k=1}^nw_k\).
    \begin{enumerate}
    \item If \(\sup_k(k+1)|w_k-1|<\infty\), we say that the weighted Hardy
    space \(H_\beta^2\) or the sequence \(\beta\) is of polynomial growth.
    \item If \(\sup_k(k+1)|w_k-1|=\infty\), we say that the weighted Hardy
    space \(H_\beta^2\) or the sequence \(\beta\)  is of intermediate growth.
    \end{enumerate}
    In addition, the condition \(\sup_k(k+1)|w_k-1|<\infty\) holds if and only
    if there exists a positive number \(M\) such that for each \(k \geq 1\),
    \[
    \frac{k+1}{k+M+1}\leq w_k\leq\frac{k+M+1}{k+1}.
    \]
    Such a weighted Hardy space \(H_\beta^2\) or the sequence \(\beta\) is said to be of \(M\)-polynomial
    growth.
    \end{definition}
    
    \begin{theorem}[{\cite[Theorem~2.2]{HouJiang}}]\label{thm:hou-jiang}
    Let \(H_\beta^2\) be the weighted Hardy space of polynomial growth
    induced by a weight sequence \(w=\{w_k\}_{k=1}^{\infty}\).
    If \(\psi(z)\in H_\beta^2\) satisfies
    \(\psi(\mathbb D)\subseteq\mathbb D\), then \(C_\psi\) is bounded on \(H_\beta^2\).
    \end{theorem}
    
    Lef\`{e}vre, Li, Queff\'elec and Rodr\'iguez-Piazza \cite{LLQR} gave a complete
    characterization of weighted Hardy spaces for both families of bounded composition operators in terms
    of slow oscillation and essential decrease of the squared weights
    \(b_k=\beta_k^2\).
    
    \begin{definition}\label{def:slowly-oscillating}
    A sequence \(b\) is called slowly oscillating if there are positive constants \(c\) and \(C\) with
    \(c<1<C\) such that
    \begin{equation}\label{eq:slow-oscillation}
    c\leq\frac{b_m}{b_n}\leq C
    \qquad\text{when }n/2\leq m\leq2n.
    \end{equation}
    \end{definition}
    
    \begin{remark}
    This is equivalent to the existence of a locally bounded function
    \(\rho\colon(0,\infty)\to(0,\infty)\)
   such that
    \[
    \frac{1}{\rho(n/m)}\leq\frac{b_m}{b_n}\leq\rho(m/n),\qquad m,n\geq1 .
    \]
    \end{remark}
    
    \begin{theorem}[{\cite[Theorem~1.1]{LLQR}}]\label{thm:llqr-automorphisms}
    Let \(b\) be a sequence of positive numbers, and let
    \[
    T_a(z)=\frac{a+z}{1+\bar a z}
    \]
    for \(a\in\mathbb D\). Let \({\beta}_n=\sqrt{b_n}\). The following assertions are equivalent:
    \begin{enumerate}
    \item For some \(a\in\mathbb D\setminus\{0\}\), the map \(T_a\) induces
    a bounded composition operator \(C_{T_a}\) on \(H_\beta^2\).
    \item For all \(a\in\mathbb D\), the maps \(T_a\) induce bounded
    composition operators \(C_{T_a}\) on \(H_\beta^2\).
    \item \(b\) is slowly oscillating.
    \end{enumerate}
    \end{theorem}
    
    \begin{definition}\label{def:essentially-decreasing}
    A sequence of positive numbers \(b=(b_n)_{n\geq0}\) is said to be
    essentially decreasing if, for some constant \(C\geq1\), we have
    \begin{equation}\label{eq:essential-decrease}
    b_m\leq Cb_n\qquad\text{for all }m\geq n\geq0.
    \end{equation}
    \end{definition}
    
    \begin{remark}
    Inspired by \cite[section~2]{LLQR}, we say that \(b\) is essentially decreasing if the shift operator
    on \(H_\beta^2\) is power bounded. If \(b\) is essentially decreasing and
    if we set
    \[
    \widetilde b_n=\sup_{m\geq n}b_m,
    \]
    the sequence \(\widetilde b=(\widetilde b_n)\) is non-increasing and we have
    \(b_n\leq\widetilde b_n\leq Cb_n\). In particular,
    \(H_\beta^2=H_{\widetilde\beta}^2\) with equivalent norms, and
    \(H_{\widetilde\beta}^2\) is continuously embedded in \(H_\beta^2\),
    where \(\widetilde\beta_n=\sqrt{\widetilde b_n}\).
    \end{remark}
    
    \begin{theorem}[{\cite[Theorem~1.2]{LLQR}}]\label{thm:llqr-all-symbols}
    Let \(b\) be a sequence of positive numbers. Then all composition
    operators \(C_f\) with \(f(z)\in H_\beta^2\) and
    \(f(\mathbb D)\subseteq\mathbb D\) on \(H_\beta^2\) are bounded if and only if \(b\) is
    essentially decreasing and slowly oscillating.
    \end{theorem}

    Theorems \ref{thm:llqr-automorphisms} and \ref{thm:llqr-all-symbols}
    identify the weight classes for which we seek representatives of polynomial
    growth. Our approach draws on the theory of regular variation, introduced
    by Karamata \cite{Karamata}; see Feller \cite{Feller} for applications in
    probability. For the connections between regularly varying, extended
    regularly varying, and \(O\)-regularly varying functions and sequences, see
    \cite{BinghamGoldieTeugels,AljancicArandelovic,JimenezGarridoEtAl}.
    
    We interpolate the logarithms of the weights on the dyadic scale. This
    produces an equivalent weight of polynomial growth from any slowly
    oscillating weight. When the
    original weight is also essentially decreasing, we first take a
    non-increasing envelope; the interpolation then preserves monotonicity.
    Combining this construction with the known boundedness criteria yields
    our two main results.

    \begingroup
	\renewcommand{\thetheorem}{A}
	\begin{theorem}
    Let \(\beta\) be a sequence of positive numbers, and let
    \[
    T_a(z)=\frac{a+z}{1+\bar a z}
    \]
    for \(a\in\mathbb D\). Then, the map \(T_a\) induces a bounded composition
    operator \(C_{T_a}\) on \(H_\beta^2\) for all \(a\in\mathbb D\) if and only
    if there exists a positive sequence
    \(\widetilde\beta=(\widetilde\beta_n)_{n\geq0}\) of polynomial growth such that
    \[
    \beta\asymp\widetilde\beta
    \]
   	\end{theorem}
	\addtocounter{theorem}{-1}
	\endgroup

    \begin{remark}
    The theorem means that the map \(T_a\) induces a bounded composition
    operator \(C_{T_a}\) on \(H_\beta^2\) for all \(a\in\mathbb D\) if and only
    if \(H_\beta^2\) coincides with some polynomial-growth weighted Hardy
    space in the sense of \cite{HouJiang}, with equivalent norms under
    the identity mapping.
    \end{remark}
    
    \begin{remark}
    Every automorphism $\varphi$ of $\mathbb D$ can be written as
    $\varphi=R_\theta\circ T_a$, where $a\in\mathbb D$ and
    $R_\theta(z)=e^{i\theta}z$. Since rotations preserve the moduli of
    Taylor coefficients, $C_{R_\theta}$ is unitary on $H_\beta^2$.
    Thus $C_\varphi=C_{T_a}\circ C_{R_\theta}$ is bounded if and only if
    $C_{T_a}$ is bounded. Consequently, Theorem~A characterizes
    boundedness of the composition operators induced by all disk
    automorphisms. By Theorem~1.5, it is also equivalent to require
    that $C_{T_a}$ be bounded for some $a\in\mathbb D\setminus\{0\}$.
    \end{remark}
    
    \begingroup
	\renewcommand{\thetheorem}{B}
	\begin{theorem}
    Let \(\beta\) be a sequence of positive numbers. Every analytic self-map
    \(\psi\colon\mathbb D\to\mathbb D\) in \(H_\beta^2\) induces a bounded composition operator
    on \(H_\beta^2\) if and only if there exists a non-increasing positive sequence \(\alpha\) of polynomial growth such that,
     \[\alpha\asymp\beta.\] 
	\end{theorem}
	\addtocounter{theorem}{-1}
	\endgroup

 The major work of the present article is providing a regularization from slowly oscillating (and essentially decreasing) sequences to sequences of polynomial growth (and non-increase).

	\section{Proofs of two theorems}
	We first establish the weight regularization result and then deduce Theorem A and Theorem B. For the convenience of presentation, the following are some preparations before the proofs.

    The slowly oscillating property remains invariant under the equivalence.
    
	\begin{lemma}\label{2.1}
		Let \(u,v\) be two sequences of positive numbers. If \(u \asymp v\), then \(u\) is slowly oscillating if and only if \(v\) is slowly oscillating. 
	\end{lemma} 
	\begin{proof}
		Since \(u \asymp v\), there are constants \(0 < A \leq B < \infty\), such that \[A \leq \frac{v_n}{u_n} \leq B, \hspace{4pt} n\geq 0.\] 
		If \(u\) is slowly oscillating, there exist positive constants \(c < 1< C\), such that 
		\[c \leq \frac{u_m}{u_n} \leq C, \quad \text{when} \hspace{4pt} n/2 \leq m \leq 2n.\]
		For \(n/2 \leq m \leq 2n\), we have,
		\[\frac{A}{B}\cdot c \leq \frac{Au_m}{Bu_n} \leq \frac{v_m}{v_n} \leq \frac{Bu_m}{Au_n} \leq \frac{B}{A}\cdot C.\] 
		This means that \(v\) is slowly oscillating. The converse follows by symmetry.  
	\end{proof}
	
	The slowly oscillating property is also invariant under positive powers.
	
	\begin{lemma}\label{2.2}
		Let \(u\) be a sequence of positive numbers. For any fixed \(r>0\), \(u\) is slowly oscillating if and only if \(u^r\) is slowly oscillating.  
	\end{lemma}
	\begin{proof}
		If \(u\) is slowly oscillating, there exist positive constants \(c < 1 < C\), such that
		\[c \leq \frac{u_m}{u_n} \leq C, \quad \text{when} \hspace{4pt} n/2 \leq m \leq 2n.\]
		For \(u^r\), when \(n/2 \leq m \leq 2n\), there is,
		\[c^r \leq \left(\frac{u_m}{u_n}\right)^r = \frac{u_m^r}{u_n^r} \leq C^r.\]
		Then \(u^r\) is slowly oscillating.
        The converse follows by applying the same argument with exponent \(1/r\)
	\end{proof}
	
	In the present article, \(\beta_n = \sqrt{b_n}\). It follows from Lemma \ref{2.2} that \(b\) is slowly oscillating if and only if \(\beta\) is slowly oscillating. Then, in Theorem \ref{thm:llqr-automorphisms} and Theorem \ref{thm:llqr-all-symbols}, we could replace \(b\) with \(\beta\).

	The essentially decreasing property is also invariant under the equivalence.
	
	\begin{lemma}\label{2.3}
		Let \(u,v\) be two sequences of positive numbers. If \(u \asymp v\), then \(u\) is essentially decreasing if and only if \(v\) is essentially decreasing.
	\end{lemma}
	\begin{proof}
		Since \(u \asymp v\), there exist constant \(0 < A \leq B < \infty\), such that \[A \leq \frac{v_n}{u_n} \leq B, \hspace{4pt} n\geq 0.\] 
		And if \(u\) is essentially decreasing, then for some constant \(C \geq 1\), for all
		\(m \geq n \geq 0\), \[u_m \leq Cu_n.\]
		Then, for \(v\), for all \(m \geq n \geq 0\),
		\[v_m \leq Bu_m \leq BCu_n \leq \frac{BC}{A}v_n = C'v_n,\]
		since \(A \leq B\), \(C'=BC/A \geq 1\), then \(v\) is essentially decreasing.
        The converse follows by interchanging \(u\) and \(v\). 
	\end{proof}
	\indent Adjust a finite number of initial terms of the sequence, it will not change the polynomial growth condition and the slowly oscillating property.
	\begin{lemma}\label{2.4}
		Let \(u\) be a sequence of positive numbers, and \(\widetilde{u}\) be a positive numbers sequence obtained by adjusting a finite number of initial terms of \(u\). Then the following two statements hold.
		    \begin{enumerate}
			\item If \(u\) satisfies the condition of polynomial growth,  so does \(\widetilde{u}\).
			\item If \(u\) is slowly oscillating, then \(\widetilde{u}\) is also slowly oscillating.
			\end{enumerate}
	\end{lemma} 
	\begin{proof}
		Let \(k= \min\{m; \hspace{4pt} u_n = \widetilde{u}_n,\hspace{4pt} \text{for all} \hspace{4pt} n\geq m\}\}\). If \(u\) satisfies the condition of polynomial growth, then
		\[\sup_{n \geq 1}(n+1) \left| \frac{u_{n}}{u_{n-1}} - 1 \right| =M < \infty.\]
		For \(\widetilde{u}\), let \[M' = \sup_{1\leq n \leq k}(n+1) \left| \frac{\widetilde{u}_{n}}{\widetilde{u}_{n-1}} - 1 \right|,\]
		then 
		\begin{align*}
			\sup_{n \geq 1}(n+1) \left| \frac{\widetilde{u}_{n}}{\widetilde{u}_{n-1}} - 1 \right| &\leq \sup_{1\leq n \leq k}(n+1) \left| \frac{\widetilde{u}_{n}}{\widetilde{u}_{n-1}} - 1 \right| + \sup_{n \geq k+1}(n+1) \left| \frac{\widetilde{u}_{n}}{\widetilde{u}_{n-1}} - 1 \right|\\
			&\leq M' + \sup_{n \geq k+1}(n+1) \left| \frac{u_{n}}{u_{n-1}} - 1 \right| \leq M'+ M <\infty.
		\end{align*}
		So \(\widetilde{u}\) satisfies the condition of polynomial growth.\\
		\noindent Now suppose that \(u\) is slowly oscillating. Since \(\widetilde{u}\) is obtained by adjusting the first \(k+1\) terms of \(u\), let
		\[A = \min\{1,\inf_{0\leq n\leq k}\frac{\widetilde{u}_n}{u_n}\}, \quad B = \max\{1,\sup_{0\leq n \leq k}\frac{\widetilde{u}_n}{u_n}\},\]
		then \(0<A\leq B<\infty\) and
		\[A \leq \frac{\widetilde{u}_n}{u_n}\leq B, n \geq 0. \]
		It shows that \(u \asymp \widetilde{u}\). So \(\widetilde{u}\) is slowly oscillating by Lemma \ref{2.1}.
	\end{proof}

	Together with previous preliminaries and the results of Theorem \ref{thm:llqr-automorphisms} and Theorem \ref{thm:llqr-all-symbols}, we can obtain our main theorems. 
	
	\noindent \textbf{Proof of Theorem A.} 
	It's enough to prove that \(\beta\) is slowly oscillating if and only if there is a weight sequence \(\widetilde{\beta}\) of polynomial growth such that \(\widetilde{\beta} \asymp \beta \). If so, by Theorem \ref{thm:llqr-automorphisms} and Lemma \ref{2.2}, it suffices to characterize the slow oscillation of \(\beta\).

	First assume \(\beta_n\) is slowly oscillating. Normalize it, then let
	\[
	c_n = \frac{\beta_n}{\beta_0}, \quad n \ge 0.
	\]
	Clearly, \(c\) is equivalent to \(\beta\), then \(c\) is also slowly oscillating. 
	Take \(A \ge 1\) such that when \(n/2 \le m \le 2n\),
	\[
	A^{-1} \le \frac{c_m}{c_n} \le A.
	\]
	Let
	\[
	x_k = \ln c_{2^k}, \quad k = 0, 1, 2, \dots
	\]
	By the definition of slow oscillation,
	\begin{equation}\label{1}
		|x_{k+1} - x_k| \le \ln A. 
	\end{equation}
	Let \(F : [0, \infty) \to \mathbb{R}\) be the function satisfying \(F(k) = x_k\) and linear on each \([k, k+1]\). 
	Then define
	\begin{equation}\label{2}
		d_n = \exp(F(\log_2 n)), \quad n \ge 1. 
	\end{equation}
	
	When \(2^k \le n < 2^{k+1}\),  \(c_n / c_{2^k} \in [A^{-1}, A]\). Meanwhile, by (\ref{1}), \(F(\log_2 n)\) lies between \(x_k\) and \(x_{k+1}\), hence we have
	\[
	|F(\log_2 n) - x_k| \le \ln A.
	\]
	Therefore,
	\[
	|\ln d_n - \ln c_n| \le 2 \ln A,
	\]
	which yields the explicit comparability estimate
	\begin{equation}
		A^{-2} \le \frac{d_n}{c_n} \le A^2. 
	\end{equation}
	
	Furthermore, by (\ref{1}), \(F\) is a Lipschitz function with Lipschitz constant not exceeding \(\ln A\). Then for \(n \ge 2\), we can get
	\begin{align*}
		\left| \ln \frac{d_n}{d_{n-1}} \right| &\le \ln A \, |\log_2 n - \log_2(n-1)| \\
		&= \frac{\ln A}{\ln 2} \ln \frac{n}{n-1} \le \frac{\ln A}{(n-1) \ln 2}.
	\end{align*}
	Using \(|e^t - 1| \le e^{|t|} |t|\), we obtain
	\[
	\left| \frac{d_n}{d_{n-1}} - 1 \right| = O(1/n),
	\]
	i.e.,     
	\begin{equation}
		\sup_{n \ge 2} n \left| \frac{d_n}{d_{n-1}} - 1 \right| < \infty. 
	\end{equation}
	In particular, \(d_n \asymp c_n\) and \(d_n / d_{n-1} \to 1\).

	Let \(\widetilde{\beta}_0 = 1\), \(\widetilde{\beta}_n = d_n\) (\(n \ge 1\)). By Lemma \ref{2.4}, a finite number of initial terms will not affect the boundedness of the supremum, so \(\widetilde{\beta}\) satisfies the polynomial growth condition. Meanwhile 
	\[
	\widetilde{\beta}_n \asymp c_n = \frac{\beta_n}{\beta_0} \asymp \beta_n,
	\]
	Then we have
	\[\widetilde{\beta}_n \asymp \beta_n.\]
	Conversely, assume there exists \(\widetilde{\beta}\) satisfying the conditions, and denote
	\[
	\widetilde{w}_n = \frac{\widetilde{\beta}_n}{\widetilde{\beta}_{n-1}}, \quad M = \sup_{n \ge 1} (n+1) |\widetilde{w}_n - 1| < \infty.
	\]
	When \(n\) is sufficiently large, we have 
	$$|\widetilde{w}_n - 1| \le 1/2,$$
	hence
	\begin{equation}
		|\ln \widetilde{w}_n| \le 2 |\widetilde{w}_n - 1| \le \frac{2M}{n+1}. 
	\end{equation}
	If \(n \le m \le 2n\) and \(n\) is sufficiently large, then
	\begin{align*}
		\left| \ln \frac{\widetilde{\beta}_m}{\widetilde{\beta}_n} \right| = \left| \sum_{j=n+1}^m \ln \widetilde{w}_j \right| \le 2M \sum_{j=n+1}^{2n} \frac{1}{j+1} \le C_M,
	\end{align*}
	where \(C_M\) is independent of \(m, n\). \\
	The case \(n/2 \le m \le n\) is obtained by swapping \(m, n\); a finite number of initial terms are absorbed into the constant. Therefore \(\widetilde{\beta}\) is slowly oscillating. Finally, using \(\beta \asymp \widetilde{\beta}\) and the invariance of slow oscillation under equivalent weights, we obtain that \(\beta\) is slowly oscillating. \hfill \(\square\)\\
	
	\noindent \textbf{Proof of Theorem B.} 
	By Theorem \ref{thm:llqr-all-symbols}, the boundedness for all analytic self-maps is equivalent to  \(\beta\) being slowly oscillating and essentially decreasing.
	
	Suppose \(\beta\) is essentially decreasing and slowly oscillating. Define the monotone envelope,
	\[
	\beta_n^\downarrow = \sup_{m \ge n} \beta_m.
	\]
	Since \(\beta\) is essentially decreasing, there exist constant \(K \geq 1\) such that 
	\[
	\beta_n \le \beta_n^\downarrow \le K \beta_n,
	\]
	thus \(\beta^\downarrow \asymp \beta\), and \(\beta^\downarrow\) is non-increasing. Equivalent weights preserve slow oscillation, so \(\beta^\downarrow\) is still slowly oscillating. For
	\[
	a_n = \frac{\beta_n^\downarrow}{\beta_0^\downarrow}\asymp \beta_n,
	\]
	perform the dyadic logarithmic interpolation in the part of slow oscillating implies the existence of a regular representative in the proof of Theorem A. Since \(a_{2^k}\) is non-increasing, the interpolation function \(F\) is also non-increasing, so the resulting \(l_n\) is non-increasing, and satisfies
	\[
	l_n \asymp a_n, \quad \sup_{n \ge 2} n |l_n/l_{n-1} - 1| < \infty.
	\]
	Letting \(\alpha_0 = 1, \alpha_n = \frac{l_n}{l_1}\), then the sequence \(\alpha\) has the required properties.
	
	Conversely, if \(\alpha\) satisfies the condition in Theorem B, then \(\alpha\) is non-increasing, hence essentially decreasing; it satisfies the polynomial growth condition, so by the part of the polynomial growth condition implies slow oscillating in the proof of Theorem A, \(\alpha\) is slowly oscillating. Both properties are preserved under equivalent weights by Lemma \ref{2.1} and Lemma \ref{2.3}, so \(\beta\) is essentially decreasing and slowly oscillating. \hfill \(\square\)

	\begin{remark}
		Theorem B shows that: if one studies the boundedness of the composition operators induced by all analytic self-maps, one can first choose in each equivalence class , on which every analytic self-map induces a bounded composition operator, a convenient regular representative that simultaneously has
		\[
		c_{n+1} \le c_n, \quad \frac{c_n}{c_{n-1}} = 1 + O(1/n)
		\]
		This both preserves the boundedness of all composition operators and allows the use of local weight estimates in \cite{HouJiang}. If \(\beta\) is slowly oscillating but not essentially decreasing, then Theorem \ref{thm:llqr-all-symbols} also guarantees the existence of some analytic self-map \(\psi: \mathbb{D} \to \mathbb{D}\), such that \(C_\psi\) is unbounded. 
	\end{remark}
	
	\begingroup
	\renewcommand{\theexample}{}
	\begin{example}
		Let  \(h_0 = 0\) and \(h_k = \sum_{j=1}^{k}\frac{1}{j}\) for \(k\geq 1\), and  let
		\[\beta_0 = 1, \quad \beta_n = \exp(-h_{\lfloor\log_2n\rfloor}) \ \ \text{for} \  n \geq 1.\]
		The sequence \(\beta\) remains constant over dyadic intervals and its only downward jumps occur form \(n= 2^k-1\) to \(n=2^k\) for \(k\geq 1\), where
		\[\frac{\beta_{2^k}}{\beta_{2^k-1}} = e^{-1/k}.\] 
		Then for \(\frac{1}{2}n\leq m \leq 2n\), 
		\[e^{-1}\leq \frac{\beta_m}{\beta_n} \leq e,\]
		and \(w_n = \frac{\beta_n}{\beta_{n-1}}\to 1\), but \(2^k(1-e^{-1/k})\to \infty\). It shows that \(\beta\) is non-increasing and slowly oscillating but does not satisfy the polynomial growth condition. Since \(h_k = \ln k + O(1)\) as \(k \to \infty\), we have
		\[\beta_n \asymp \frac{1}{\ln(n+2)}.\]
		Let \(\alpha_n = \ln 2/\ln(n+2)\)(\(n\geq 0 \)), then \(\alpha_0 = 1,\alpha\) is non-increasing and
		\[ \left| \frac{\alpha_n}{\alpha_{n-1}}-1 \right| = \frac{\ln((n+2)/(n+1))}{\ln(n+2)} = O(\frac{1}{n\ln n}).\] 
		Hence \(\alpha \asymp \beta\), \(\alpha\) is a monotone regular representative of \(\beta\) under the equivalence relation, satisfying the polynomial growth condition.
	\end{example}
	\endgroup

	\section*{Declarations}
	
	\noindent \textbf{Ethics approval}
	
	\noindent Not applicable.
	
	\noindent \textbf{Conflict of interest}
	
	\noindent The authors declare that there is no conflict of interest or competing interest.
	
	\noindent \textbf{Funding}
	
	\noindent The third author was partially supported by the National Natural Science Foundation of China (Grant No. 12471120).
	
	\noindent \textbf{Authors' contributions}
	
	\noindent All authors contributed equally to this work.
	
	\noindent \textbf{Availability of data and materials}
	
	\noindent  Not applicable.

\end{document}